\documentclass[11pt,lettersize]{amsart}
\usepackage[T1]{fontenc}
\usepackage{lmodern}
\usepackage[margin=29mm]{geometry}
\usepackage{amsmath,amssymb,amsthm,mathtools}
\usepackage{booktabs,array}
\usepackage[hidelinks]{hyperref}
\allowdisplaybreaks[2]
\numberwithin{equation}{section}
\newtheorem{theorem}{Theorem}[section]
\newtheorem{lemma}[theorem]{Lemma}
\newtheorem{proposition}[theorem]{Proposition}
\newtheorem{corollary}[theorem]{Corollary}
\theoremstyle{definition}
\newtheorem{example}[theorem]{Example}
\newtheorem{remark}[theorem]{Remark}
\DeclareMathOperator{\Fix}{Fix}
\DeclareMathOperator{\EP}{EP}
\DeclareMathOperator{\dist}{dist}

\newcommand{\R}{\mathbb{R}}
\newcommand{\N}{\mathbb{N}}
\newcommand{\norm}[1]{\lVert #1\rVert}
\newcommand{\ip}[2]{\langle #1,#2\rangle}
\newcommand{\id}{\mathrm{Id}}

\title[Strong Viscosity Convergence and Weight-Dependent Rates]{Strong Viscosity Convergence and Weight-Dependent Rates for Countable \texorpdfstring{$W$}{W}-Mapping Systems}
\author[E. Sulaver]{Emma Sulaver}
\address[E. Sulaver]{Independent Researcher, Calgary, Alberta, Canada}
\email{emmasulaver@gmail.com}


\begin{document}
\maketitle

\begin{abstract}
We investigate a hybrid viscosity method for the simultaneous approximation of a
solution of an equilibrium problem, a general system of two variational
inequalities, and the common fixed points of a countable family of nonexpansive
operators in a real Hilbert space. The nested $W$-mapping at each iteration may
use a different finite prefix and a different row of relaxation weights.
A componentwise descent inequality permits local-in-index bounds on the
weights in place of a uniform upper bound strictly below one. The result
covers fixed profiles whose partial products have a positive limit, including
families for which the $W$-mappings oscillate. The equilibrium parameters
may vary arbitrarily above a positive constant, and the implicit mixing
parameters may approach zero. Strong convergence to the viscosity-selected
solution is established using a residual estimate for the complete hybrid
operator and a detailed subsequence argument. Under a weighted H\"older
error bound, we establish explicit rates for feasibility and norm convergence.
For countable coordinate projections we obtain matching upper and lower bounds
for geometric, polynomial and positive-product profiles, together with an
evaluation-complexity analysis for growing prefixes. Computations for the
coordinate model and an affine problem with all three blocks active illustrate
the dependence on the weights and the truncation schedule.
\end{abstract}

\section{Introduction}\label{sec:intro}

Computational problems formulated through nonlinear operators often involve
several simultaneous requirements. A solution may be required to satisfy an
equilibrium condition, a coupled system of variational inequalities, and
countably many fixed-point conditions. A viscosity term selects a distinguished
solution when the common solution set contains more than one point. This
selection is important in infinite-dimensional spaces, where weak convergence
alone gives limited control of the norm error.

Viscosity approximation was introduced by Moudafi \cite{Moudafi2000}. The
general system of two variational inequalities considered here has its origins
in the work of Ceng, Wang and Yao \cite{CengWangYao2008}. The equilibrium
resolvent framework of Blum and Oettli \cite{BlumOettli1994} and Combettes
and Hirstoaga \cite{CombettesHirstoaga2005} permits equilibrium constraints
to be incorporated into fixed-point schemes. Shimoji and Takahashi
\cite{ShimojiTakahashi2001} constructed nested maps associated with infinite
families of nonexpansive operators. The approximation of the common fixed
points of countable families also received systematic treatment in
\cite{AoyamaKimuraTakahashiToyoda2007}. Abstract convergence results for
viscosity iterations driven by sequences of quasinonexpansive mappings
were established by Aoyama and Kohsaka \cite{AoyamaKohsaka2014}.

The present investigation is directly motivated by four related contributions
of Yazdi and Hashemi Sababe. An extragradient method for joint equilibrium,
split feasibility and fixed-point conditions was developed in
\cite{YazdiSababe2021}. The method in \cite[Theorem 3.3]{YazdiSababe2022}
combines an equilibrium resolvent, two projected forward steps and nested
$W$-mappings. The hybrid method in
\cite[Theorems 3.1 and 4.1]{YazdiSababe2023} incorporates an implicit
mixing of the current iterate with the output of the two variational
inequality steps. Their subsequent contribution \cite{YazdiSababe2024}
treats equilibrium and fixed-point problems and applications to split
problems. In the $W$-mapping results of \cite{YazdiSababe2022,YazdiSababe2023},
a condition of the form $0<\lambda_j\le b<1$ gives geometric control of
the successive differences of the nested maps. The convergence argument
uses this control together with regularity conditions on the algorithmic
parameters.

For fixed weights, the influence of a constraint deep in a $W$-mapping
depends on the partial products
\[
\Lambda_j=\prod_{i=1}^j\lambda_i.
\]
A geometric profile makes this influence very small at large indices.
Weights approaching one provide alternative partial products, including
polynomial decay and even a positive limiting product. The latter regime
raises a mathematical difficulty because the individual nested maps need
not converge. Consequently, a useful convergence analysis must control
the residual of each prescribed fixed-point constraint directly at the
finite level.

We develop such a framework through a weighted descent estimate. Its
quantitative form also gives a link between the geometry of the common
solution set and the speed of viscosity selection. This aspect complements
the residual-rate theory of Halpern iteration for a single nonexpansive
mapping \cite{Lieder2021}, the H\"older error-bound analysis of Halpern
schemes for finite convex feasibility \cite{BarrosEtAl2026}, and the
more general regularity framework for common fixed-point problems of
Liu and Louren\c{c}o \cite{LiuLourenco2024}.

The main results of this paper are as follows.
\begin{enumerate}
\item We establish a finite-level descent estimate for nested $W$-mappings.
It controls an explicit weighted sum of individual fixed-point residuals.
For each fixed index, the relevant coefficient depends on a finite
number of weights.
\item We prove strong convergence of a hybrid viscosity method with a
triangular array of weights that is locally bounded away from zero and
one. The prefix lengths may vary arbitrarily subject to tending to
infinity. For fixed weights, every sequence in $(0,1)$ is admissible.
The equilibrium parameters may oscillate or grow, and the implicit mixing
parameters may tend to zero. A separate result treats approximate
implementation of the implicit step.
\item We characterize the partial-product condition ensuring convergence
of fixed-profile nested maps for all nonexpansive families. A reflection
example gives two distinct subsequential limits when the limiting product
is positive, while the viscosity iterates still converge. Scalar examples
also show the consequences of losing local weight bounds.
\item We prove quantitative feasibility and norm estimates under a
weighted H\"older error bound. For an infinite coordinate model, we
derive sharp rates for different weight profiles and determine the
trade-off between prefix growth and cumulative map evaluations.
\end{enumerate}
The abstract viscosity principle is established in the literature
\cite{AoyamaKohsaka2014}. The specific new analysis below concerns the
nested finite maps, the implicit equilibrium--variational inequality
block, their joint residual estimates, and the weight-dependent rates.
A comparison of the directly related convergence assumptions is given
in Table~\ref{tab:assumptions} after the main theorem.

\section{Problem formulation and basic operator estimates}\label{sec:setting}

Throughout, $H$ is a real Hilbert space with scalar product
$\ip{\cdot}{\cdot}$ and norm $\norm{\cdot}$. Let $C\subset H$ be
nonempty, closed and convex. For a self-map $T$ of $C$, write
$\Fix(T)=\{x\in C:Tx=x\}$. A mapping is nonexpansive if
$\norm{Tx-Ty}\le\norm{x-y}$. For $c>0$ we shall use the two-point
descent inequality
\begin{equation}\label{eq:two-point}
 \norm{Tx-Ty}^2
 \le \norm{x-y}^2-c\norm{(\id-T)x-(\id-T)y}^2.
\end{equation}
In particular, if $p\in\Fix(T)$, then
$\norm{Tx-p}^2+c\norm{x-Tx}^2\le\norm{x-p}^2$.

We recall two Hilbert-space facts and give their relevant derivations.
For $0\le t\le1$ and $h,k\in H$,
\begin{equation}\label{eq:convex-identity}
 \norm{th+(1-t)k}^2=t\norm{h}^2+(1-t)\norm{k}^2
                     -t(1-t)\norm{h-k}^2.
\end{equation}
For $a,b>0$,
\begin{equation}\label{eq:weighted-cauchy}
 a\norm{h}^2+b\norm{k}^2\ge
 (a^{-1}+b^{-1})^{-1}\norm{h+k}^2.
\end{equation}
The second inequality follows from Cauchy--Schwarz applied to
$\sqrt a\,h$ and $\sqrt b\,k$ with coefficients $a^{-1/2}$ and
$b^{-1/2}$.

The metric projection $P_C:H\to C$ satisfies
\begin{equation}\label{eq:projection}
 u=P_Cx\quad\Longleftrightarrow\quad
 \ip{x-u}{z-u}\le0\quad(z\in C).
\end{equation}
Taking $u=P_Cx$ and $v=P_Cy$ in this characterization and adding the
two inequalities gives
$\norm{u-v}^2\le\ip{x-y}{u-v}$. Expansion of the squared residual
therefore yields
\begin{equation}\label{eq:firm-proj}
 \norm{P_Cx-P_Cy}^2+
 \norm{(\id-P_C)x-(\id-P_C)y}^2\le\norm{x-y}^2.
\end{equation}

Let $\phi:C\times C\to\R$ be a bifunction satisfying the usual
Blum--Oettli assumptions:
\begin{enumerate}
\item[(E1)] $\phi(x,x)=0$ for every $x\in C$.
\item[(E2)] $\phi(x,y)+\phi(y,x)\le0$ for all $x,y\in C$.
\item[(E3)] $\limsup_{t\downarrow0}\phi((1-t)x+tz,y)\le\phi(x,y)$
for all $x,y,z\in C$.
\item[(E4)] For each $x\in C$, the function $\phi(x,\cdot)$ is convex
and weakly lower semicontinuous on $C$.
\end{enumerate}
Define
\[
 \EP(\phi)=\{x\in C:\phi(x,y)\ge0\text{ for every }y\in C\}.
\]
For $r>0$, the equilibrium resolvent $Q_r:H\to C$ is specified by
\begin{equation}\label{eq:Q}
 v=Q_r u\quad\Longleftrightarrow\quad
 \phi(v,y)+\frac1r\ip{y-v}{v-u}\ge0
 \qquad(y\in C).
\end{equation}
The classical equilibrium resolvent theorem under (E1)--(E4)
ensures existence for every $u\in H$ and $r>0$
\cite{BlumOettli1994,CombettesHirstoaga2005}. The following
properties, including a comparison across different resolvent parameters,
will be needed.

\begin{lemma}\label{lem:resolvent}
For all $r,s>0$ and $u,u'\in H$, the following assertions hold.
\begin{enumerate}
\item The resolvent $Q_r$ is single-valued and satisfies
\begin{equation}\label{eq:Q-firm}
 \norm{Q_r u-Q_r u'}^2+
 \norm{(\id-Q_r)u-(\id-Q_r)u'}^2\le\norm{u-u'}^2.
\end{equation}
\item $\Fix(Q_r|_C)=\EP(\phi)$.
\item If $v=Q_ru$, then
\begin{equation}\label{eq:Q-identity}
 v=Q_s\left(v+\frac{s}{r}(u-v)\right),\qquad
 \norm{v-Q_s v}\le\frac{s}{r}\norm{u-v}.
\end{equation}
\end{enumerate}
\end{lemma}
\begin{proof}
Choose solutions $v=Q_r u$ and $v'=Q_r u'$. Substitute $y=v'$ in
the inequality for $v$ and $y=v$ in the inequality for $v'$. On adding,
monotonicity of $\phi$ yields
\[
 0\le \ip{v'-v}{v-u}+\ip{v-v'}{v'-u'}
      =\ip{v-v'}{u-u'}-\norm{v-v'}^2.
\]
For $u=u'$ this proves uniqueness. In general, expansion of
$\norm{(u-u')-(v-v')}^2$ gives \eqref{eq:Q-firm}.
Putting $u=v$ in \eqref{eq:Q} shows that $v$ is a fixed point precisely
when $\phi(v,y)\ge0$ for every $y\in C$.

For the last assertion, set $h=v+(s/r)(u-v)$. Since
$(v-h)/s=(v-u)/r$, the inequality in \eqref{eq:Q} for $(r,u)$ is
identical to that for $(s,h)$. Uniqueness gives $Q_sh=v$. Applying
nonexpansiveness, obtained from \eqref{eq:Q-firm}, to $h$ and $v$
proves the residual estimate.
\end{proof}

Let $A,B:C\to H$ be respectively $\eta_A$- and $\eta_B$-cocoercive,
where $\eta_A,\eta_B>0$. Thus
\begin{equation}\label{eq:coco}
 \ip{Ax-Ay}{x-y}\ge\eta_A\norm{Ax-Ay}^2
 \quad(x,y\in C),
\end{equation}
with an analogous inequality for $B$. Given
$0<\nu<2\eta_A$ and $0<\mu<2\eta_B$, we consider the system
\begin{equation}\label{eq:gsvi}
\begin{cases}
 \ip{\nu A\widehat x+x-\widehat x}{z-x}\ge0,& z\in C,\\
 \ip{\mu Bx+\widehat x-x}{z-\widehat x}\ge0,& z\in C,
\end{cases}
\end{equation}
for the pair $(x,\widehat x)\in C\times C$. Introduce
\[
 F_A=P_C(\id-\nu A),\qquad
 F_B=P_C(\id-\mu B),\qquad G=F_A\circ F_B.
\]

\begin{lemma}\label{lem:G}
A pair $(x,\widehat x)$ solves \eqref{eq:gsvi} exactly when
$x\in\Fix(G)$ and $\widehat x=F_Bx$. Moreover, $F_A,F_B$ and $G$
satisfy \eqref{eq:two-point} with respective positive constants
\[
 c_A=1-\frac{\nu}{2\eta_A},\qquad
 c_B=1-\frac{\mu}{2\eta_B},\qquad
 c_G=(c_A^{-1}+c_B^{-1})^{-1}.
\]
\end{lemma}
\begin{proof}
By \eqref{eq:projection}, the second inequality of \eqref{eq:gsvi}
is equivalent to $\widehat x=P_C(x-\mu Bx)$. The first is equivalent
to $x=P_C(\widehat x-\nu A\widehat x)$. These conditions together are
equivalent to $x=Gx$ and $\widehat x=F_Bx$.

For $x,y\in C$, put $d_0=x-y$,
$d_1=(\id-\nu A)x-(\id-\nu A)y$, and $d_2=F_Ax-F_Ay$.
Cocoercivity gives
\begin{align*}
 \norm{d_1}^2
 &=\norm{d_0}^2-2\nu\ip{Ax-Ay}{d_0}+\nu^2\norm{Ax-Ay}^2\\
 &\le\norm{d_0}^2-\nu(2\eta_A-\nu)\norm{Ax-Ay}^2\\
 &=\norm{d_0}^2-\left(\frac{2\eta_A}{\nu}-1\right)\norm{d_0-d_1}^2.
\end{align*}
By \eqref{eq:firm-proj}, $\norm{d_2}^2\le\norm{d_1}^2-
\norm{d_1-d_2}^2$. Add these two inequalities and apply
\eqref{eq:weighted-cauchy} to $d_0-d_1$ and $d_1-d_2$.
The resulting coefficient is
\[
 \left[\left(\frac{2\eta_A}{\nu}-1\right)^{-1}+1\right]^{-1}
 =1-\frac{\nu}{2\eta_A}=c_A.
\]
The analogous calculation for $B$ gives $c_B$. To obtain the estimate
for $G$, use the estimates for $F_B$ on $x,y$ and for $F_A$ on
$F_Bx,F_By$. Their two residual differences add to
$(x-y)-(Gx-Gy)$. Another application of
\eqref{eq:weighted-cauchy} yields the stated $c_G$.
\end{proof}

Let $T_j:C\to C$ be nonexpansive for every $j\in\N$. We assume
\begin{equation}\label{eq:Gamma}
 \Gamma=\EP(\phi)\cap\Fix(G)\cap
           \bigcap_{j=1}^{\infty}\Fix(T_j)\ne\varnothing.
\end{equation}

\begin{lemma}\label{lem:demiclosed}
For a nonexpansive self-map $T$ of $C$, $\Fix(T)$ is closed and
convex. Furthermore, if $z_k\rightharpoonup z$ in $H$,
$z_k\in C$, and $\norm{z_k-Tz_k}\to0$, then $z\in\Fix(T)$.
\end{lemma}
\begin{proof}
Closedness follows from continuity. If $p_1,p_2\in\Fix(T)$, let
$z=(1-t)p_1+tp_2$, $0<t<1$. Nonexpansiveness implies
$\norm{Tz-p_1}\le t\norm{p_1-p_2}$ and
$\norm{Tz-p_2}\le(1-t)\norm{p_1-p_2}$. Apply
\eqref{eq:convex-identity}, with its weights arranged so the
center is $z$, to obtain
\[
 \norm{Tz-z}^2=(1-t)\norm{Tz-p_1}^2+t\norm{Tz-p_2}^2
               -t(1-t)\norm{p_1-p_2}^2\le0.
\]
Thus $Tz=z$.

For the weak-limit assertion, weak closedness gives $z\in C$.
Writing $e_k=\norm{z_k-Tz_k}$, we have
\[
 \norm{z_k-Tz}\le e_k+\norm{Tz_k-Tz}
                    \le e_k+\norm{z_k-z}.
\]
After squaring and using boundedness, we obtain
$\limsup_k(\norm{z_k-Tz}^2-\norm{z_k-z}^2)\le0$.
The expression inside the limit equals
$2\ip{z_k-z}{z-Tz}+\norm{z-Tz}^2$ and therefore tends to
$\norm{z-Tz}^2$. Hence $Tz=z$.
\end{proof}

By Lemmas~\ref{lem:resolvent}--\ref{lem:demiclosed},
$\Gamma$ is closed and convex. Let $f:C\to C$ be a contraction
with constant $\kappa\in[0,1)$. The map $P_\Gamma f$ is a contraction
on $\Gamma$. Its unique fixed point $q$ is characterized by
\begin{equation}\label{eq:selected}
 q=P_\Gamma f(q)\quad\Longleftrightarrow\quad
 q\in\Gamma,\qquad
 \ip{q-f(q)}{z-q}\ge0\quad(z\in\Gamma).
\end{equation}
For a constant anchor $f(x)=a\in C$, this reduces to
$q=P_\Gamma a$. In the general case, the second member of the
variational inequality pair is recovered as $\widehat q=F_Bq$.

\section{Finite nested maps and componentwise descent}\label{sec:nested}

Choose positive integers $m_n$ and a triangular array of real weights
$\lambda_{n,j}$, $1\le j\le m_n$. Our assumptions are
\begin{align}
 &m_n\longrightarrow\infty,\qquad 0<\lambda_{n,j}<1,
    \label{eq:depth}\\
 &\text{for each fixed }j\text{ there are }0<\ell_j\le u_j<1\nonumber\\
 &\text{such that }\ell_j\le\lambda_{n,j}\le u_j
 \text{ for all sufficiently large }n.\label{eq:local}
\end{align}
In \eqref{eq:local}, the index $j$ belongs to the prefix for all
sufficiently large $n$, by \eqref{eq:depth}. The bounds may depend on
$j$. For each row set
\begin{equation}\label{eq:W}
 U_{n,m_n+1}=\id,\qquad
 U_{n,j}=(1-\lambda_{n,j})\id+\lambda_{n,j}T_j U_{n,j+1},
 \quad j=m_n,\ldots,1,\qquad W_n=U_{n,1}.
\end{equation}
Function composition in \eqref{eq:W} is evaluated from right to left.
We adopt the notation
\begin{equation}\label{eq:weights}
 \Lambda_{n,0}=1,\qquad
 \Lambda_{n,j}=\prod_{i=1}^j\lambda_{n,i},\qquad
 d_{n,j}=\Lambda_{n,j}(1-\lambda_{n,j}).
\end{equation}
For $1\le j\le m_n$ define
\begin{equation}\label{eq:omega}
 \omega_{n,j}=
 \begin{cases}
 \min\{d_{n,j},d_{n,j+1}\},&j<m_n,\\
 d_{n,m_n},&j=m_n.
 \end{cases}
\end{equation}
All of these coefficients are positive.

\begin{theorem}\label{thm:nested}
Every $U_{n,j}$ is nonexpansive and fixes each common fixed point of
$T_1,\ldots,T_{m_n}$. For such a common fixed point $p$ and every
$x\in C$, put
\[
 \Delta_{W,n}(x;p)=\norm{x-p}^2-\norm{W_nx-p}^2.
\]
Then
\begin{align}
 &\Delta_{W,n}(x;p)\ge
 \sum_{j=1}^{m_n} d_{n,j}\norm{T_j U_{n,j+1}x-x}^2,\label{eq:depthloss}\\
 &\sum_{j=1}^{m_n}\omega_{n,j}\norm{T_jx-x}^2
             \le4\Delta_{W,n}(x;p),\label{eq:weightedloss}\\
 &\norm{W_nx-x}^2\le
          \frac{\lambda_{n,1}}{1-\lambda_{n,1}}\Delta_{W,n}(x;p).
          \label{eq:outerloss}
\end{align}
Also $\sum_{j=1}^{m_n}\omega_{n,j}\le1$ and
$\Fix(W_n)=\bigcap_{j=1}^{m_n}\Fix(T_j)$.
\end{theorem}
\begin{proof}
Fix $n$ and suppress its subscript on $U,\lambda,\Lambda,d,\omega$.
Backward induction in \eqref{eq:W} gives the nonexpansiveness and
common fixed-point property, because convex combinations and
compositions of nonexpansive maps are nonexpansive. Set
$m=m_n$ and let
\[
 h_j=T_jU_{j+1}x-x,\qquad
 D_j=\norm{x-p}^2-\norm{U_jx-p}^2
 \qquad (1\le j\le m).
\]
Set $D_{m+1}=0$ and $h_{m+1}=0$. Applying
\eqref{eq:convex-identity} to the two terms defining $U_jx$ gives
\begin{align*}
 \norm{U_jx-p}^2
 &=(1-\lambda_j)\norm{x-p}^2
    +\lambda_j\norm{T_jU_{j+1}x-p}^2
    -\lambda_j(1-\lambda_j)\norm{h_j}^2\\
 &\le (1-\lambda_j)\norm{x-p}^2+
    \lambda_j\norm{U_{j+1}x-p}^2
    -\lambda_j(1-\lambda_j)\norm{h_j}^2.
\end{align*}
It follows that
\[
 D_j\ge\lambda_j D_{j+1}+\lambda_j(1-\lambda_j)\norm{h_j}^2.
\]
Multiply this inequality by $\Lambda_{j-1}$ and sum from $j=1$
to $m$. The terms involving $D_2,\ldots,D_m$ cancel, and
$D_{m+1}=0$. This proves \eqref{eq:depthloss}.

For $j<m$, nonexpansiveness of $T_j$ and the identity
$U_{j+1}x-x=\lambda_{j+1}h_{j+1}$ imply
\[
 \norm{T_jx-x}\le\norm{h_j}+\norm{T_jx-T_jU_{j+1}x}
                \le\norm{h_j}+\lambda_{j+1}\norm{h_{j+1}}.
\]
For $j=m$, $h_m=T_mx-x$. Hence for $j<m$,
\[
 \omega_j\norm{T_jx-x}^2\le
 2d_j\norm{h_j}^2+2d_{j+1}\norm{h_{j+1}}^2,
\]
and for $j=m$ it is bounded by $d_m\norm{h_m}^2$.
Upon summation, each term $d_j\norm{h_j}^2$ occurs with total
coefficient at most four. This gives \eqref{eq:weightedloss}.
Since $W_nx-x=\lambda_1h_1$,
\eqref{eq:depthloss} also yields \eqref{eq:outerloss}.

The mass of the weights is controlled by
\[
 \sum_{j=1}^m\omega_j\le\sum_{j=1}^m d_j
 \le\sum_{j=1}^m\Lambda_{j-1}(1-\lambda_j)
 =\sum_{j=1}^m(\Lambda_{j-1}-\Lambda_j)=1-\Lambda_m\le1.
\]
Finally, if $W_nx=x$, then $\Delta_{W,n}(x;p)=0$.
By positivity of $\omega_j$ and \eqref{eq:weightedloss},
$T_jx=x$ for every $j\le m$. The reverse containment follows
from the fixed-point property of $U_j$.
\end{proof}

\begin{corollary}\label{cor:local}
Assume \eqref{eq:depth}--\eqref{eq:local}. For every fixed $j$,
there exists $\varepsilon_j>0$ such that
$\omega_{n,j}\ge\varepsilon_j$ for all sufficiently large $n$.
If $x_n\in C$ and
$\Delta_{W,n}(x_n;p)\to0$ for a common fixed point $p$ of
the infinite family, then
\[
 \norm{x_n-W_nx_n}\to0,qquad
 \norm{x_n-T_jx_n}\to0\quad\text{for each fixed }j.
\]
\end{corollary}
\begin{proof}
For $k=j,j+1$, the products defining $d_{n,k}$ eventually satisfy
\[
 d_{n,k}\ge (1-u_k)\prod_{i=1}^k\ell_i>0.
\]
The minimum of these two lower bounds is a valid
$\varepsilon_j$ because $m_n>j$ eventually. Apply
\eqref{eq:weightedloss} to the fixed index $j$. For the outer
residual use \eqref{eq:outerloss} and the bound
$\lambda_{n,1}/(1-\lambda_{n,1})\le u_1/(1-u_1)$.
\end{proof}

For fixed $\lambda_j\in(0,1)$, let $W^{(m)}$ denote the map
from \eqref{eq:W} with depth $m$ and weights
$\lambda_1,\ldots,\lambda_m$. Write
$\Lambda_0=1$ and $\Lambda_m=\prod_{j=1}^m\lambda_j$.

\begin{proposition}\label{prop:limit}
Suppose the nonexpansive family has a common fixed point.
If $\Lambda_m\to0$, then $W^{(m)}$ converges uniformly on bounded
subsets of $C$ to a nonexpansive self-map $W$ with
\[
 \Fix(W)=\bigcap_{j=1}^{\infty}\Fix(T_j).
\]
Conversely, if $\Lambda_m\to L>0$, there is a nonexpansive
family with a common fixed point for which $W^{(m)}x$ has two
distinct subsequential limits for every nonzero $x$.
\end{proposition}
\begin{proof}
Fix a common fixed point $p$, and take integers $k>m$.
At level $m+1$, the depth-$m$ recursion has the identity map,
whereas the depth-$k$ recursion has the map $U_{k,m+1}$.
Comparing the two recursions through the preceding $m$ levels
and using nonexpansiveness yields
\begin{align}
 \norm{W^{(k)}x-W^{(m)}x}
 &\le\Lambda_m\norm{U_{k,m+1}x-x}\notag\\
 &\le2\Lambda_m\norm{x-p}.\label{eq:tail}
\end{align}
Consequently, $W^{(m)}x$ is Cauchy for each $x$, uniformly when
$x$ ranges over a bounded set. Closedness of $C$ and the
nonexpansiveness of the finite maps show that its limit $W$ is
a nonexpansive self-map of $C$. It fixes every common fixed point.
If $Wx=x$, then
$\norm{x-p}^2-\norm{W^{(m)}x-p}^2\to0$. Applying
Corollary~\ref{cor:local} to the constant input $x$ and the fixed
profile proves $T_jx=x$ for every $j$.

For the converse, take any nonzero real Hilbert space, $C=H$,
and set $T_j=-\id$ for every $j$. The common fixed point is zero.
Repeated substitution in the scalar nested recursion gives
\begin{equation}\label{eq:reflection}
 W^{(m)}x=
 \left(\sum_{j=1}^m(-1)^{j-1}
       (\Lambda_{j-1}-\Lambda_j)+(-1)^m\Lambda_m\right)x.
\end{equation}
Indeed, each substitution multiplies the next scalar factor by
$-\lambda_j$ and adds $1-\lambda_j$, with the last factor equal
to one. Since
$\sum_{j=1}^{\infty}(\Lambda_{j-1}-\Lambda_j)=1-L$,
the series in \eqref{eq:reflection} converges absolutely to some
real number $c$. The even and odd subsequences tend respectively to
$(c+L)x$ and $(c-L)x$. These differ for $L>0$ and $x\ne0$.
\end{proof}

\begin{example}\label{ex:profiles}
Three illustrative fixed profiles are
\begin{equation}\label{eq:profiles}
 \begin{array}{lll}
 \lambda_j=\lambda\in(0,1),&\Lambda_m=\lambda^m,
      &\text{geometric},\\[1mm]
 \lambda_j=\dfrac{j}{j+1},&\Lambda_m=\dfrac1{m+1},
      &\text{harmonic product},\\[2mm]
 \lambda_j=1-\dfrac1{(j+1)^2},&
 \Lambda_m=\dfrac{m+2}{2(m+1)},&\text{positive product}.
 \end{array}
\end{equation}
The last formula follows by telescoping
$\lambda_j=j(j+2)/(j+1)^2$. In the reflection example,
the harmonic-product profile guarantees convergence of the
$W^{(m)}$, while the positive-product profile gives distinct
even and odd limits. The main convergence theorem below applies
to both profiles.
\end{example}

\section{The hybrid viscosity method and strong convergence}\label{sec:strong}

Let $r_*>0$ be fixed. We permit parameters $r_n$ and $t_n$ satisfying
\begin{equation}\label{eq:rt}
 r_n\ge r_*,\qquad 0<t_n\le1.
\end{equation}
For $r\ge r_*$ and $0<t\le1$, define the operator
$R_{r,t}:C\to C$ by the implicit relation
\begin{equation}\label{eq:R}
 y=R_{r,t}x
 \quad\Longleftrightarrow\quad
 y=GQ_r\bigl(tx+(1-t)y\bigr).
\end{equation}
The defining right-hand side is a contraction in $y$ with
constant at most $1-t$. Therefore, for each $x\in C$, it has
a unique fixed point by completeness of $C$.
For two inputs $x,x'$ with outputs $y,y'$, nonexpansiveness
of $GQ_r$ gives
\[
 \norm{y-y'}\le t\norm{x-x'}+(1-t)\norm{y-y'}.
\]
Division by $t>0$ proves that $R_{r,t}$ is nonexpansive.

\begin{lemma}\label{lem:R}
Let $p\in\EP(\phi)\cap\Fix(G)$, $x\in C$ and
$r\ge r_*$, $0<t\le1$. Write
\[
 y=R_{r,t}x,\qquad u=tx+(1-t)y,\qquad v=Q_ru,
 \qquad \Delta_R=\norm{x-p}^2-\norm{y-p}^2.
\]
With $c_*=(1+c_G^{-1})^{-1}>0$, the following estimates hold:
\begin{align}
 t\Delta_R &\ge t(1-t)\norm{x-y}^2
                  +\norm{u-v}^2+c_G\norm{v-y}^2,\label{eq:tD}\\
 \Delta_R &\ge c_*\norm{x-y}^2,\label{eq:Rdescent}\\
 \norm{Q_{r_*}x-x}&\le K_Q\sqrt{\Delta_R},
 \qquad \norm{Gx-x}\le K_G\sqrt{\Delta_R},\label{eq:Rres}
\end{align}
where one may take
\[
 K_Q=2c_*^{-1/2}+2c_G^{-1/2}+1,\qquad
 K_G=2c_*^{-1/2}+c_G^{-1/2}.
\]
In particular, $\Fix(R_{r,t})=\EP(\phi)\cap\Fix(G)$.
\end{lemma}
\begin{proof}
From $p=Q_rp=Gp$ and Lemmas~\ref{lem:resolvent} and \ref{lem:G},
\begin{align*}
 \norm{v-p}^2+\norm{u-v}^2&\le\norm{u-p}^2,\\
 \norm{y-p}^2+c_G\norm{v-y}^2&\le\norm{v-p}^2.
\end{align*}
Add these inequalities and expand $\norm{u-p}^2$ using
\eqref{eq:convex-identity}. Moving the resulting term
$(1-t)\norm{y-p}^2$ to the left gives \eqref{eq:tD}.
By \eqref{eq:weighted-cauchy},
\[
 \norm{u-v}^2+c_G\norm{v-y}^2\ge
 c_*\norm{u-y}^2=c_*t^2\norm{x-y}^2.
\]
Since $c_*<1$, dividing \eqref{eq:tD} by $t$ now yields
\[
 \Delta_R\ge(1-t+c_*t)\norm{x-y}^2
              \ge c_*\norm{x-y}^2.
\]
In particular $\Delta_R\ge0$, and
\eqref{eq:tD} gives
$\norm{u-v}\le\sqrt{\Delta_R}$ and
$\norm{v-y}\le c_G^{-1/2}\sqrt{\Delta_R}$.
Here we have used only $t\le1$, so the constants are uniform when
$t$ is small.

The comparison formula \eqref{eq:Q-identity}, with $s=r_*$,
gives $\norm{Q_{r_*}v-v}\le\norm{u-v}$.
Since $\norm{x-v}\le\norm{x-y}+\norm{y-v}$, we obtain
\begin{align*}
 \norm{Q_{r_*}x-x}
 &\le \norm{Q_{r_*}x-Q_{r_*}v}+\norm{Q_{r_*}v-v}
                  +\norm{v-x}\\
 &\le2\norm{x-v}+\norm{u-v}
 \le K_Q\sqrt{\Delta_R}.
\end{align*}
Using $Gv=y$ and nonexpansiveness also gives
\[
 \norm{Gx-x}\le\norm{Gx-Gv}+\norm{y-x}
              \le\norm{x-v}+\norm{x-y}\le K_G\sqrt{\Delta_R}.
\]
Every common fixed point of $Q_r$ and $G$ solves \eqref{eq:R} with
$y=x$. Conversely, if $y=x$, then $\Delta_R=0$.
By \eqref{eq:Rres}, $Q_{r_*}x=x$ and $Gx=x$. Lemma~\ref{lem:resolvent}
identifies the first condition with $x\in\EP(\phi)$.
\end{proof}

Use the finite maps $W_n$ in \eqref{eq:W} and set
$R_n=R_{r_n,t_n}$ and $S_n=W_nR_n$. For $p\in\Gamma$, write
\[
 \mathcal D_n(x;p)=\norm{x-p}^2-\norm{S_nx-p}^2.
\]
Define the observable weighted residual by
\begin{equation}\label{eq:En}
 E_n(x)^2=\norm{Q_{r_*}x-x}^2+\norm{Gx-x}^2+
          \sum_{j=1}^{m_n}\omega_{n,j}\norm{T_jx-x}^2 .
\end{equation}
It uses the fixed reference resolvent parameter $r_*$.

\begin{theorem}
\label{thm:joint}
Every $S_n$ is nonexpansive and fixes $\Gamma$. There is a finite
constant $K_0>0$ depending only on $c_G$ such that
\begin{equation}\label{eq:joint}
 E_n(x)^2\le K_0\mathcal D_n(x;p)
 \qquad(x\in C,\ p\in\Gamma,\ n\ge1).
\end{equation}
If \eqref{eq:depth}--\eqref{eq:local} hold, then there is
$K_1>0$ such that for all sufficiently large $n$,
\begin{equation}\label{eq:jointouter}
 \norm{x-S_nx}^2\le K_1\mathcal D_n(x;p)
 \qquad(x\in C,\ p\in\Gamma).
\end{equation}
In particular, along any subsequence with indices tending to infinity
on which $\mathcal D_n(x_n;p)\to0$, all the residuals
\[
 \norm{x_n-R_nx_n},\quad \norm{x_n-S_nx_n},\quad
 \norm{Q_{r_*}x_n-x_n},\quad \norm{Gx_n-x_n},\quad
 \norm{T_jx_n-x_n}\ (j\text{ fixed})
\]
tend to zero. Every weak cluster point of that subsequence belongs to
$\Gamma$.
\end{theorem}
\begin{proof}
Nonexpansiveness follows from that of $W_n,R_n$. Their common
fixed-point property follows from Theorem~\ref{thm:nested} and
Lemma~\ref{lem:R}. With $y=R_nx$ and $w=W_ny$, decompose the decrease as
\begin{equation}\label{eq:jointsplit}
 \mathcal D_n(x;p)=
 \underbrace{\norm{x-p}^2-\norm{y-p}^2}_{D_R}
 +\underbrace{\norm{y-p}^2-\norm{w-p}^2}_{D_W}.
\end{equation}
Both terms are nonnegative. The two equilibrium and variational
inequality residuals are bounded in squared norm by
$(K_Q^2+K_G^2)D_R$, by \eqref{eq:Rres}.
For each fixed-point residual, nonexpansiveness gives
\[
 \norm{T_jx-x}\le 2\norm{x-y}+\norm{T_jy-y}.
\]
Squaring with $(a+b)^2\le2a^2+2b^2$ and summing with weights
$\omega_{n,j}$, we obtain
\begin{align*}
 \sum_{j=1}^{m_n}\omega_{n,j}\norm{T_jx-x}^2
 &\le8\norm{x-y}^2\sum_{j=1}^{m_n}\omega_{n,j}
        +2\sum_{j=1}^{m_n}\omega_{n,j}\norm{T_jy-y}^2\\
 &\le8c_*^{-1}D_R+8D_W.
\end{align*}
We used \eqref{eq:Rdescent}, the mass bound and
\eqref{eq:weightedloss}. Thus $K_0=\max\{K_Q^2+K_G^2+8c_*^{-1},8\}$
is admissible in \eqref{eq:joint}.

By the triangle inequality, \eqref{eq:Rdescent} and
\eqref{eq:outerloss},
\[
 \norm{x-w}^2\le2\norm{x-y}^2+2\norm{y-w}^2
 \le 2c_*^{-1}D_R+
             \frac{2\lambda_{n,1}}{1-\lambda_{n,1}}D_W.
\]
The upper bound $u_1<1$ in \eqref{eq:local} gives a uniform
$K_1$ for all sufficiently large $n$.

If $\mathcal D_n(x_n;p)\to0$ on the specified subsequence,
then \eqref{eq:joint} and \eqref{eq:jointouter} prove the
convergence of the resolvent, $G$ and $S_n$ residuals.
The $R_n$ residual tends to zero by \eqref{eq:Rdescent}.
For every fixed $j$, Corollary~\ref{cor:local} gives an eventual
positive lower bound on $\omega_{n,j}$. Hence
\eqref{eq:joint} implies $\norm{T_jx_n-x_n}\to0$ there.
For any weakly convergent subsubsequence, apply
Lemma~\ref{lem:demiclosed} to $Q_{r_*}|_C$, $G$ and each of the
fixed maps $T_j$. Its weak limit lies in every set in
\eqref{eq:Gamma}.
\end{proof}

Let $x_1\in C$. The proposed algorithm is
\begin{equation}\label{eq:algorithm}
 \begin{cases}
 u_n=t_n x_n+(1-t_n)y_n,\\
 v_n=Q_{r_n}u_n,\\
 z_n=P_C(v_n-\mu Bv_n),\\
 y_n=P_C(z_n-\nu Az_n),\\
 x_{n+1}=\alpha_n f(x_n)+(1-\alpha_n)W_n y_n .
 \end{cases}
\end{equation}
The first four equations are equivalent to $y_n=R_nx_n$,
and define their variables uniquely. The outer update is
$x_{n+1}=\alpha_n f(x_n)+(1-\alpha_n)S_nx_n$.
Each iterate belongs to $C$.

\begin{theorem}\label{thm:main}
Assume (E1)--(E4), \eqref{eq:coco}, \eqref{eq:Gamma},
\eqref{eq:depth}--\eqref{eq:local} and \eqref{eq:rt}, with
$0<\nu<2\eta_A$ and $0<\mu<2\eta_B$. Let $f:C\to C$
be a $\kappa$-contraction, $0\le\kappa<1$, and suppose
\begin{equation}\label{eq:anchor}
 0<\alpha_n<1,\qquad
 \alpha_n\longrightarrow0,\qquad
 \sum_{n=1}^{\infty}\alpha_n=\infty.
\end{equation}
Then the sequence defined by \eqref{eq:algorithm} converges
strongly to the point $q$ characterized by \eqref{eq:selected}.
In addition, $u_n,v_n,y_n,W_n y_n\to q$ and
$z_n\to F_Bq$ in norm.
\end{theorem}
\begin{proof}
Let $c=1-\kappa\in(0,1]$, and let $q$ be the unique point in
\eqref{eq:selected}. We divide the proof into four steps.

\medskip
\noindent\emph{Step 1. Boundedness.}
Because $S_nq=q$ and $S_n$ is nonexpansive,
\begin{align*}
 \norm{x_{n+1}-q}
 &\le \alpha_n\norm{f(x_n)-q}
             +(1-\alpha_n)\norm{S_nx_n-q}\\
 &\le (1-c\alpha_n)\norm{x_n-q}
             +\alpha_n\norm{f(q)-q}.
\end{align*}
Consequently, an induction gives
\[
 \norm{x_n-q}\le
 M:=\max\{\norm{x_1-q},c^{-1}\norm{f(q)-q}\}.
\]
The same bound holds for $R_nx_n$ and $S_nx_n$ by nonexpansiveness
and their fixed-point property. Also
$\norm{f(x_n)-q}\le\kappa M+\norm{f(q)-q}$.
With $w_n=S_nx_n$ it follows that for some $M_1$ independent of $n$,
\begin{equation}\label{eq:wnear}
 \norm{x_{n+1}-w_n}
 =\alpha_n\norm{f(x_n)-w_n}\le M_1\alpha_n\to0.
\end{equation}

\medskip
\noindent\emph{Step 2. Decrease and weak cluster points.}
Write $a_n=\norm{x_n-q}^2$ and
$D_n=\mathcal D_n(x_n;q)$. The difference of the squares
$\norm{x_{n+1}-q}^2$ and $\norm{w_n-q}^2$ has absolute value at most
\[
 \norm{x_{n+1}-w_n}
 \bigl(\norm{x_{n+1}-q}+\norm{w_n-q}\bigr)\le2MM_1\alpha_n.
\]
Consequently,
\begin{equation}\label{eq:difference}
 0\le D_n\le a_n-a_{n+1}+2MM_1\alpha_n.
\end{equation}
Consider any subsequence of indices $n_k\to\infty$ satisfying
$\liminf_k(a_{n_k+1}-a_{n_k})\ge0$. By
\eqref{eq:anchor} and \eqref{eq:difference}, $D_{n_k}\to0$.
Theorem~\ref{thm:joint} implies that all weak cluster points
of $\{x_{n_k}\}$ belong to $\Gamma$, and that
$\norm{x_{n_k}-w_{n_k}}\to0$. Combined with \eqref{eq:wnear},
this shows
$\norm{x_{n_k+1}-x_{n_k}}\to0$. The two subsequences have the
same weak cluster points.

Set $b_n=\ip{f(q)-q}{x_{n+1}-q}$. The sequence $\{b_n\}$ is
bounded. From every subsequence with the above difference condition,
choose a further subsequence on which $b_{n_k}$ approaches its
limsup. Bounded sequences in a Hilbert space have weakly convergent
subsequences, so we may pass further to
$x_{n_k+1}\rightharpoonup z$. The weak cluster-point assertion gives
$z\in\Gamma$. By \eqref{eq:selected},
\[
 \lim b_{n_k}=\ip{f(q)-q}{z-q}\le0.
\]
Thus every subsequence satisfying the specified difference condition
also satisfies
\begin{equation}\label{eq:limsup}
 \limsup_k b_{n_k}\le0.
\end{equation}

\medskip
\noindent\emph{Step 3. The viscosity recurrence.}
Write $x_{n+1}-q=g_n+h_n$, where
\[
 g_n=\alpha_n(f(x_n)-f(q))+(1-\alpha_n)(w_n-q),
 \qquad h_n=\alpha_n(f(q)-q).
\]
By contraction and nonexpansiveness,
$\norm{g_n}\le (1-c\alpha_n)\sqrt{a_n}$.
The elementary identity
$\norm{g+h}^2=\norm{g}^2+2\ip{h}{g+h}-\norm{h}^2$
gives the sharper estimate
\begin{equation}\label{eq:strong-rec}
 a_{n+1}\le (1-c\alpha_n)^2 a_n+2\alpha_n b_n
 \le(1-c\alpha_n)a_n+2\alpha_n b_n.
\end{equation}

First suppose that $a_n$ is eventually nonincreasing. Its limit
exists and is nonnegative, so $a_{n+1}-a_n\to0$.
Apply \eqref{eq:limsup} to the complete tail of the sequence
to obtain $\limsup_n b_n\le0$. For any $\epsilon>0$,
eventually $2b_n\le c\epsilon$, and \eqref{eq:strong-rec} gives
$a_{n+1}-\epsilon\le(1-c\alpha_n)(a_n-\epsilon)$.
Taking positive parts and iterating from a sufficiently large index
$N$ gives
\[
 (a_{n+1}-\epsilon)_+
 \le(a_N-\epsilon)_+\prod_{k=N}^n(1-c\alpha_k)
 \le(a_N-\epsilon)_+\exp\left(-c\sum_{k=N}^n\alpha_k\right).
\]
The exponential tends to zero by \eqref{eq:anchor}. Hence
$\limsup a_n\le\epsilon$, and arbitrary $\epsilon>0$ implies
$a_n\to0$.

In the remaining case there are infinitely many strict increases.
Let $k_i$ be their increasing enumeration, so
$a_{k_i+1}>a_{k_i}$. The difference condition of Step 2
holds on this subsequence, whence $\limsup_i b_{k_i}\le0$.
The last inequality in \eqref{eq:strong-rec} implies
$c\alpha_{k_i}a_{k_i}\le2\alpha_{k_i}b_{k_i}$,
and therefore $0\le a_{k_i}\le2b_{k_i}/c$.
We conclude $a_{k_i}\to0$. Boundedness of $b_n$ and
$\alpha_n\to0$ give $a_{k_i+1}\to0$ through the same recurrence.
For every $n\ge k_1+1$, let $k_i<n$ be the last strict
increase preceding $n$. The sequence from $k_i+1$ to $n$
is nonincreasing, so $a_n\le a_{k_i+1}$. As $n\to\infty$,
these last strict increase indices tend to infinity.
It follows that $a_n\to0$.

\medskip
\noindent\emph{Step 4. Auxiliary iterates.}
We have established $x_n\to q$ in norm.
Nonexpansiveness and $R_nq=q$ show
$\norm{y_n-q}\le\norm{x_n-q}\to0$. Hence
$u_n=t_nx_n+(1-t_n)y_n\to q$, since $0<t_n\le1$.
Also $Q_{r_n}q=q$ gives
$\norm{v_n-q}\le\norm{u_n-q}\to0$.
By continuity of $F_B$, $z_n=F_Bv_n\to F_Bq$.
Finally $\norm{W_ny_n-q}\le\norm{y_n-q}\to0$.
\end{proof}

\begin{remark}
The proof of Theorem~\ref{thm:main} uses local weight bounds and the
joint descent estimate. It allows, for example,
$r_n=1$ on odd indices and $r_n=3$ on even indices, and $t_n=1$
on odd indices and $t_n=(n+1)^{-1}$ on even indices. It also permits
a nonmonotone prefix schedule, provided $m_n\to\infty$.
For a fixed profile $\lambda_{n,j}=\lambda_j\in(0,1)$,
\eqref{eq:local} holds with $\ell_j=u_j=\lambda_j$.
The choices in Example~\ref{ex:profiles} are consequently all
permitted, including the positive-product reflection case.
\end{remark}

\begin{table}[htbp]
\centering
\caption{Comparison with the directly related $W$-mapping convergence
theorems. The variation condition on a sequence $s_n$ means
$\sum_n|s_{n+1}-s_n|<\infty$.}
\label{tab:assumptions}
\small
\begin{tabular}{@{}p{.26\linewidth}p{.22\linewidth}p{.22\linewidth}p{.21\linewidth}@{}}
\toprule
Condition & \cite[Thm.~3.3]{YazdiSababe2022} &
\cite[Thm.~4.1]{YazdiSababe2023} & Theorem~\ref{thm:main}\\
\midrule
Depth & $n$ & $n$ & $m_n\to\infty$\\
Weights & Fixed, $0<\lambda_j\le b<1$ &
Fixed, $0<\lambda_j\le b<1$ & Row-dependent, local bounds
\eqref{eq:local}\\
Viscosity weights & \eqref{eq:anchor} and variation &
\eqref{eq:anchor} and variation & \eqref{eq:anchor}\\
Equilibrium parameters & Positive lower bound and variation &
Positive lower bound and variation & $r_n\ge r_*>0$\\
Implicit parameters & $t_n=1$ & Positive lower bound and variation &
$0<t_n\le1$\\
\bottomrule
\end{tabular}
\end{table}

\begin{corollary}\label{cor:explicit}
The explicit scheme
\[
 x_{n+1}=\alpha_n f(x_n)+(1-\alpha_n)W_n GQ_{r_n}x_n
\]
converges strongly to $q$ under the assumptions of
Theorem~\ref{thm:main}. In addition,
$\alpha_n=1/(n+1)$ and any finite depth schedule $m_n\to\infty$
may be used.
\end{corollary}
\begin{proof}
Take $t_n=1$ in \eqref{eq:algorithm} and apply
Theorem~\ref{thm:main}. The proposed viscosity sequence satisfies
\eqref{eq:anchor}.
\end{proof}

For $t_n>0$ and an input $x\in C$, inner Picard iteration applies
the contraction $y\mapsto GQ_{r_n}(t_nx+(1-t_n)y)$.
This gives a computable stopping certificate even when the contraction
factor approaches one.

\begin{proposition}\label{prop:inexact}
Under the assumptions of Theorem~\ref{thm:main}, suppose that the
implicit output is replaced by a point $\widetilde y_n\in C$
satisfying
\begin{equation}\label{eq:inner-error}
 \norm{\widetilde y_n-GQ_{r_n}(t_n\widetilde x_n+
                         (1-t_n)\widetilde y_n)}
       \le t_n\delta_n
\end{equation}
with $\delta_n\ge0$. Define
\[
 \widetilde x_{n+1}=\alpha_nf(\widetilde x_n)
             +(1-\alpha_n)W_n\widetilde y_n.
\]
If either $\delta_n/\alpha_n\to0$ or
$\sum_{n=1}^{\infty}\delta_n<\infty$, then
$\widetilde x_n\to q$ in norm.
\end{proposition}
\begin{proof}
Let $y=R_n\widetilde x_n$. By \eqref{eq:R} and
\eqref{eq:inner-error},
\[
 \norm{\widetilde y_n-y}
 \le t_n\delta_n+(1-t_n)\norm{\widetilde y_n-y},
\]
so $\norm{\widetilde y_n-R_n\widetilde x_n}\le\delta_n$.
Compare the inexact iteration with the exact iteration \eqref{eq:algorithm}
started at the same initial point. For
$e_n=\norm{\widetilde x_n-x_n}$, the contraction property of $f$
and nonexpansiveness of $W_n,R_n$ give
\begin{equation}\label{eq:inexact-rec}
 e_{n+1}\le(1-c\alpha_n)e_n+\delta_n,qquad c=1-\kappa.
\end{equation}
If $\delta_n/\alpha_n\to0$, then for every $\epsilon>0$,
$\delta_n\le c\alpha_n\epsilon$ eventually. Applying the
positive-part product argument used in the proof of
Theorem~\ref{thm:main} proves $e_n\to0$.

In the summable case, iteration of \eqref{eq:inexact-rec} from
$N$ gives
\[
 e_{n+1}\le e_N\prod_{k=N}^n(1-c\alpha_k)
       +\sum_{j=N}^n\delta_j\prod_{k=j+1}^n(1-c\alpha_k)
 \le e_N\prod_{k=N}^n(1-c\alpha_k)+\sum_{j=N}^{\infty}\delta_j .
\]
Taking the limsup as $n\to\infty$ and then letting $N\to\infty$
gives $e_n\to0$. In both cases the conclusion follows from
$x_n\to q$.
\end{proof}

The next result identifies simple obstructions to removing the
local weight bounds wholesale. It also explains the competition between
the viscosity coefficient and the strength of the constraint correction.

\begin{proposition}\label{prop:failure}
Under the remaining assumptions of Theorem~\ref{thm:main},
strong convergence to $q$ may fail if either the local lower bound
or the local upper bound on the weights is omitted.
\end{proposition}
\begin{proof}
In both examples use $C=H=\R$, $A=B=0$, $\phi=0$,
$r_n=t_n=1$, $m_n=n$, $f(x)=1$, $x_1=1$ and
$\alpha_n=1/(n+1)$. The implicit map is the identity.

For the local lower bound, take $T_1x=0$, $T_j=\id$ for $j\ge2$,
and $\lambda_{n,1}=(n+1)^{-2}$,
$\lambda_{n,j}=1/2$ for $2\le j\le n$. Then
$W_nx=(1-\lambda_{n,1})x$ and $\Gamma=\{0\}$.

For the upper bound, take $T_1=T_2=-\id$ and
$T_j=\id$ for $j\ge3$. For $n\ge2$ choose
$\lambda_{n,1}=1/2$, $\lambda_{n,2}=1-(n+1)^{-2}$, and
$\lambda_{n,j}=1/2$ for $3\le j\le n$. For the first row
take $\lambda_{1,1}=1/2$. In this case, for $n\ge2$,
$U_{n,2}=(1-2\lambda_{n,2})\id$, and consequently
$W_n=\lambda_{n,2}\id$. Again $\Gamma=\{0\}$.
The first update gives $x_2=1/2$ in the second example.

In either construction the iteration, for all $n\ge2$, has
the scalar form
\[
 x_{n+1}=\alpha_n+(1-\alpha_n)(1-\gamma_n)x_n,
 \qquad\gamma_n=(n+1)^{-2}.
\]
The values lie in $[0,1]$. Set $e_n=1-x_n$. Then
\[
 (n+1)e_{n+1}=n e_n+n\gamma_n x_n\le n e_n+n\gamma_n.
\]
After summation from $2$ to $n$, we obtain
$(n+1)e_{n+1}\le2e_2+\sum_{k=2}^n k/(k+1)^2=O(1+\log n)$.
Thus $x_n\to1$, whereas $q=0$ in both examples.
\end{proof}

\section{Quantitative convergence under weighted error bounds}
\label{sec:rates}

The componentwise descent estimate can be used to derive rates when
the weighted residual determines the distance to the common solution
set. The weights in \eqref{eq:En} are explicit and computable from
the current row. In infinite dimensions, a finite prefix may leave
some constraints untested. We therefore include a quantitative
remainder in the error bound.

Let $K\subset C$ be a bounded set containing the iterates of
\eqref{eq:algorithm}. Suppose for some constants $L>0$ and
$\theta\in(0,1]$, and some nonnegative numbers $\epsilon_n$, that
\begin{equation}\label{eq:errorbound}
 \dist(x,\Gamma)\le L E_n(x)^\theta+\epsilon_n
 \qquad(x\in K)
\end{equation}
for all sufficiently large $n$. Here $E_n$ is defined in
\eqref{eq:En}. It suffices that \eqref{eq:errorbound} hold along
the actual orbit. A sufficient finite-prefix regularity condition
is described after the rate theorem.

We first establish a scalar comparison lemma.

\begin{lemma}\label{lem:scalar-rate}
Suppose $h_n\ge0$ is bounded, $s_n=n+b$ with $b>0$,
$\beta\in(0,1]$, and $p=1/\beta$.
Let $e_n\in[0,E s_n^{-\beta}]$ for a constant $E\ge0$.
Assume there exist $M\ge0$, $\chi>0$ such that, for all sufficiently
large $n$,
\begin{align}
 h_{n+1}&\le h_n+M/s_n,\label{eq:scalar1}\\
 h_{n+1}&\le h_n-\chi h_n^p+M/s_n
       \quad\text{whenever }h_n>0\text{ and }h_n\ge2e_n.
       \label{eq:scalar2}
\end{align}
Then $h_n=O(s_n^{-\beta})$.
\end{lemma}
\begin{proof}
Choose $N$ so large that both recurrences hold for $n\ge N$,
$s_n\ge2$ and
\[
 \beta s_n^{-\beta}\le\chi 2^{-p-1}\qquad(n\ge N).
\]
Choose $D\ge1$ so large that $h_N\le D s_N^{-\beta}$,
$D>4E$, $D\ge6M$, and $M\le\chi(D/2)^p/2$.
We prove by induction that $h_n\le D s_n^{-\beta}$ for $n\ge N$.

Suppose the estimate holds at index $n$. If
$h_n\le (D/2)s_n^{-\beta}$, then \eqref{eq:scalar1} and
$\beta\le1$ imply
\[
 h_{n+1}\le (D/2)s_n^{-\beta}+M/s_n
         \le (2D/3)s_n^{-\beta}\le D(s_n+1)^{-\beta}.
\]
Indeed, $s_n/(s_n+1)\ge2/3$ and raising this fraction to
a power $\beta\le1$ can only increase it.

If $h_n>(D/2)s_n^{-\beta}$, then $h_n>0$ and
$h_n\ge2e_n$. Use \eqref{eq:scalar2}, $p\beta=1$ and $D\ge1$:
\begin{align*}
 h_{n+1}
 &\le D s_n^{-\beta}-\frac{\chi(D/2)^p-M}{s_n}\\
 &\le D s_n^{-\beta}-\frac{\chi 2^{-p-1}D}{s_n}
 \le D s_n^{-\beta}-D\beta s_n^{-\beta-1}.
\end{align*}
The convexity inequality $(s+1)^{-\beta}\ge
s^{-\beta}-\beta s^{-\beta-1}$ gives the desired induction step.
Both alternatives are therefore covered.
\end{proof}

\begin{theorem}\label{thm:rates}
Under the assumptions of Theorem~\ref{thm:main}, let
\begin{equation}\label{eq:alpha-rate}
 \alpha_n=\frac{a}{n+b},\qquad a>0,\quad b\ge a,
 \qquad \beta=\frac{\theta}{2-\theta}.
\end{equation}
Suppose \eqref{eq:errorbound} holds with
$\epsilon_n=O((n+b)^{-\beta})$. Then
\begin{equation}\label{eq:feas-rate}
 \dist(x_n,\Gamma)=O(n^{-\beta}).
\end{equation}
If additionally $2a(1-\kappa)>\beta$, then
\begin{equation}\label{eq:norm-rate}
 \norm{x_n-q}=O(n^{-\beta/2}).
\end{equation}
In particular, for a linear error bound ($\theta=1$), with
$\alpha_n=1/(n+1)$ and a constant viscosity anchor, these estimates
give $O(n^{-1})$ feasibility and $O(n^{-1/2})$ norm error.
\end{theorem}
\begin{proof}
Let $h_n=\dist(x_n,\Gamma)$ and $p_n=P_\Gamma x_n$.
By \eqref{eq:joint}, \eqref{eq:errorbound} and the definition of
$\mathcal D_n$, there is a constant
$C_0=K_0^{-1}L^{-2/\theta}>0$ such that
\begin{align}
 \dist(S_nx_n,\Gamma)^2
 &\le\norm{S_nx_n-p_n}^2\notag\\
 &=h_n^2-\mathcal D_n(x_n;p_n)\notag\\
 &\le h_n^2-C_0(h_n-\epsilon_n)_+^{2/\theta}.
 \label{eq:distance-split}
\end{align}
The right-hand side is nonnegative since the first line is.
In particular, $\dist(S_nx_n,\Gamma)\le h_n$.

The distance function to a nonempty convex set is convex.
Indeed, for $x,y\in H$ choose their projections on the set.
A convex combination of these projections belongs to the set,
and the triangle inequality gives the claimed convexity.
Since $\{f(x_n)\}$ is bounded, there is $M_f\ge0$ with
$\dist(f(x_n),\Gamma)\le M_f$. It follows that
\begin{equation}\label{eq:drec1}
 h_{n+1}\le (1-\alpha_n)\dist(S_nx_n,\Gamma)+\alpha_n M_f
            \le h_n+\frac{aM_f}{n+b}.
\end{equation}
If $h_n>0$ and $h_n\ge2\epsilon_n$, use the elementary inequality
$\sqrt{h^2-d}\le h-d/(2h)$ for $0\le d\le h^2$.
Applied to \eqref{eq:distance-split}, this gives
\begin{align*}
 \dist(S_nx_n,\Gamma)
 &\le h_n-\frac{C_0}{2h_n}(h_n-\epsilon_n)^{2/\theta}\\
 &\le h_n-\chi h_n^{2/\theta-1},
 \qquad \chi=C_0 2^{-1-2/\theta}.
\end{align*}
Together with the first inequality of \eqref{eq:drec1}, this implies
\[
 h_{n+1}\le h_n-\chi h_n^{2/\theta-1}
                          +\frac{aM_f}{n+b},
\]
because $\dist(S_nx_n,\Gamma)\ge0$ and the coefficient
$(1-\alpha_n)$ may be bounded above by one.
Since $2/\theta-1=1/\beta$, Lemma~\ref{lem:scalar-rate}
proves \eqref{eq:feas-rate}.

For the second estimate, take
$\sigma_n=\norm{x_n-q}^2$ and $c=1-\kappa$.
For $u_n'=P_\Gamma x_{n+1}$, the selection condition
\eqref{eq:selected} yields
\begin{align*}
 \ip{f(q)-q}{x_{n+1}-q}
 &=\ip{f(q)-q}{u_n'-q}+\ip{f(q)-q}{x_{n+1}-u_n'}\\
 &\le\norm{f(q)-q}h_{n+1}.
\end{align*}
The squared-coefficient estimate in \eqref{eq:strong-rec}
and \eqref{eq:feas-rate} imply that for some $B\ge0$ and all
large $n$,
\[
 \sigma_{n+1}\le(1-ca/s_n)^2\sigma_n+B s_n^{-1-\beta},
 \qquad s_n=n+b.
\]
Choose a real number $d$ with $\beta<d<2ca$. For sufficiently large
$n$, $(1-ca/s_n)^2\le1-d/s_n$ and $1-d/s_n\ge0$.
Choose $D$ such that $\sigma_N\le D s_N^{-\beta}$ at a sufficiently
large $N$ and $(d-\beta)D\ge B$. If
$\sigma_n\le D s_n^{-\beta}$ then
\begin{align*}
 \sigma_{n+1}
 &\le D s_n^{-\beta}-(dD-B)s_n^{-1-\beta}\\
 &\le D(s_n^{-\beta}-\beta s_n^{-1-\beta})
 \le D(s_n+1)^{-\beta}.
\end{align*}
Induction and taking square roots give \eqref{eq:norm-rate}.
\end{proof}

\begin{corollary}\label{cor:finite-reg}
Suppose there are a fixed integer $J$ and $L_J>0$ such that on
a bounded set containing the orbit,
\begin{equation}\label{eq:finite-reg}
 \dist(x,\Gamma)\le L_J\left(
 \norm{Q_{r_*}x-x}+\norm{Gx-x}
 +\sum_{j=1}^J\norm{T_jx-x}\right)^\theta.
\end{equation}
Then \eqref{eq:errorbound} holds for all sufficiently large $n$
with $\epsilon_n=0$. Therefore Theorem~\ref{thm:rates} applies.
\end{corollary}
\begin{proof}
Eventually $m_n\ge J+1$ and, by Corollary~\ref{cor:local}, there
exist positive numbers $\varepsilon_j$ with
$\omega_{n,j}\ge\varepsilon_j$ for $1\le j\le J$.
The first two terms inside the parentheses in
\eqref{eq:finite-reg} are bounded by $E_n(x)$ each, and the $j$th
fixed-point residual is bounded by $\varepsilon_j^{-1/2}E_n(x)$.
Using these estimates in \eqref{eq:finite-reg} proves
\eqref{eq:errorbound} with
$L=L_J(2+\sum_{j=1}^J\varepsilon_j^{-1/2})^\theta$.
\end{proof}

\begin{remark}
The constant $K_0$ in \eqref{eq:joint} is independent of the prefix
length, the row of weights and the parameters $r_n,t_n$.
The error-bound constant $L$ in \eqref{eq:errorbound} reflects
the geometry of the constraints and their effective weights.
In particular, Theorem~\ref{thm:rates} is conditional on the
specified weighted error bound. The next section studies an
infinite family where a direct coordinate analysis gives exact
orders and where uniform norm rates over all bounded anchors
are impossible.
\end{remark}

\section{Sharp weight-dependent rates for coordinate projections}
\label{sec:sharp}

We use a fully infinite-dimensional projection model to determine
what can be gained by changing the weight profile. Let
$H=C=\ell^2(\N)$ with canonical unit vectors $e_j$. Set
$A=B=0$ and $\phi=0$, and take
\[
 T_jx=x-\ip{x}{e_j}e_j,
 \qquad j\in\N.
\]
All the $T_j$ are orthogonal projections onto coordinate hyperplanes.
The resolvent and the implicit block are identities.
The common solution set is $\Gamma=\{0\}$.
Take a constant anchor $f(x)=a\in\ell^2$, initialize $x_1=a$,
and set $\alpha_n=1/(n+1)$. Use fixed weights $\lambda_j\in(0,1)$
with partial products $\Lambda_j$, and nondecreasing positive
integer depths $m_n\to\infty$. The iteration is
\begin{equation}\label{eq:diagonal-alg}
 x_{n+1}=\frac{a}{n+1}+\frac{n}{n+1}W^{(m_n)}x_n.
\end{equation}
Its norm convergence to zero follows from Theorem~\ref{thm:main}.
We now determine the exact coordinate dynamics.

\begin{lemma}\label{lem:diagonal}
For any $m\ge1$,
\begin{equation}\label{eq:diagonal-W}
 (W^{(m)}x)_j=
 \begin{cases}
 (1-\Lambda_j)x_j,&j\le m,\\
 x_j,&j>m.
 \end{cases}
\end{equation}
Let $\tau_j=\min\{k\ge1:m_k\ge j\}$ be the first activation
index. Then the coordinates of \eqref{eq:diagonal-alg} are
$x_{n,j}=a_j H_{n,j}$, where
\begin{equation}\label{eq:filter}
 H_{n,j}=
 \begin{cases}
 1,&n\le\tau_j,\\[1mm]
 \displaystyle\frac{\tau_j(1-\Lambda_j)^{n-\tau_j}
                +\bigl[1-(1-\Lambda_j)^{n-\tau_j}\bigr]/\Lambda_j}{n},
    &n>\tau_j.
 \end{cases}
\end{equation}
For all $n,j$, $0\le H_{n,j}\le1$.
\end{lemma}
\begin{proof}
Fix $j$. All $T_i$ with $i\ne j$ act identically on coordinate $j$.
If $j>m$, every level of \eqref{eq:W} acts identically on that
coordinate. If $j\le m$, then all levels $i>j$ act identically on
coordinate $j$, while level $j$ multiplies it by $1-\lambda_j$.
At each preceding level $i<j$, if the next multiplier is $c$,
the new multiplier is $1-\lambda_i+\lambda_i c$. Thus the
quantity one minus the multiplier is multiplied by $\lambda_i$
at level $i$. Iterating back to the first level gives
$1-\prod_{i=1}^j\lambda_i$, proving \eqref{eq:diagonal-W}.

At steps $k<\tau_j$, \eqref{eq:diagonal-alg} preserves the coordinate
$a_j$. Since the prefix lengths are nondecreasing, at every step
$k\ge\tau_j$ the multiplier is $1-\Lambda_j$. The normalized
scalar $H_{n,j}$ then satisfies
\[
 (n+1)H_{n+1,j}=1+n(1-\Lambda_j)H_{n,j},
 \qquad H_{\tau_j,j}=1.
\]
This recurrence is meaningful also when $a_j=0$, by defining
$H_{n,j}$ from it. Put $h_n=nH_{n,j}$. For $n\ge\tau_j$,
$h_{n+1}=1+(1-\Lambda_j)h_n$ with $h_{\tau_j}=\tau_j$.
Solving by substitution and evaluating the geometric sum gives
\eqref{eq:filter}. Each update for $H_{n,j}$ is a convex
combination of $1$ and $(1-\Lambda_j)H_{n,j}$, proving the
bounds by induction.
\end{proof}

\begin{lemma}\label{lem:filter}
There are numerical constants $c_0,C_0>0$ such that, whenever
$n\ge2$ and $\tau_j\le n/2$,
\begin{equation}\label{eq:filter-bounds}
 c_0\min\{1,(n\Lambda_j)^{-1}\}
 \le H_{n,j}\le
 C_0\min\{1,(n\Lambda_j)^{-1}\}.
\end{equation}
For every $j,n$, one also has
$H_{n,j}\ge (1-\Lambda_j)^{n-1}$.
\end{lemma}
\begin{proof}
Write $d=\Lambda_j\in(0,1)$ and $N=n-\tau_j\ge n/2$.
By \eqref{eq:filter}, retaining only the positive geometric-sum
term gives
\[
 H_{n,j}\ge\frac{1-(1-d)^N}{nd}\ge\frac{1-e^{-nd/2}}{nd}.
\]
For $v\in[0,1]$, $1-e^{-v}\ge (1-e^{-1})v$ by concavity;
for $v\ge1$, $1-e^{-v}\ge1-e^{-1}$. Applying these
bounds at $v=nd/2$ gives the lower estimate in
\eqref{eq:filter-bounds}. On the other hand,
\[
 H_{n,j}\le\frac{\tau_j}{n}e^{-nd/2}+\frac{1}{nd}.
\]
Because $\tau_j/n\le1/2$ and $ve^{-v}\le1$ for $v>0$,
the right-hand side is at most $2/(nd)$. Combining this with
$H_{n,j}\le1$ gives the upper estimate.
Finally, at any step, active or inactive, the scalar update is at least
$(1-\Lambda_j)H_{n,j}$ because $H_{n,j}\le1$ and the anchor is one.
Induction gives $H_{n,j}\ge(1-\Lambda_j)^{n-1}$.
\end{proof}

Here we take $m_n=n$ so that $\tau_j=j$, and prescribe anchors
\begin{equation}\label{eq:source}
 a_j=j^{-s-1/2},\qquad s>0.
\end{equation}
The notation $u_n\asymp v_n$ for positive quantities means that
$u_n/v_n$ is bounded above and below by positive constants
for all sufficiently large $n$.

\begin{theorem}\label{thm:sharp}
For the coordinate model \eqref{eq:diagonal-alg} with $m_n=n$
and \eqref{eq:source}, the following assertions hold.
\begin{enumerate}
\item If $\lambda_j=\lambda\in(0,1)$ then
\[
 \norm{x_n}\asymp (\log n)^{-s}.
\]
\item Suppose $\Lambda_j\asymp j^{-\sigma}$ for $\sigma>0$.
For $\sigma\ge1$,
\begin{equation}\label{eq:poly-rates}
 \norm{x_n}\asymp
 \begin{cases}
 n^{-s/\sigma},&0<s<\sigma,\\
 n^{-1}\sqrt{\log n},&s=\sigma,\\
 n^{-1},&s>\sigma.
 \end{cases}
\end{equation}
For $0<\sigma<1$, one has
$\norm{x_n}\asymp n^{-\min\{s,1\}}$.
\item If $\inf_j\Lambda_j>0$, then
$\norm{x_n}\asymp n^{-\min\{s,1\}}$.
\end{enumerate}
Thus all the displayed rates are sharp for the respective
fixed profiles and anchors.
\end{theorem}
\begin{proof}
We first note that the integral bounds for the decreasing
function $u\mapsto u^{-2s-1}$ give
\begin{equation}\label{eq:tail-anchor}
 \sum_{j>N}j^{-2s-1}\asymp N^{-2s}\qquad(N\to\infty).
\end{equation}

\medskip
\noindent\emph{Geometric case.}
Let $b_0=-\log\lambda>0$, and
$J_n=\lceil\log(2n)/b_0\rceil$.
For $j\ge J_n$, $n\Lambda_j\le1/2$, and Lemma~\ref{lem:filter}
and Bernoulli's inequality yield
\[
 H_{n,j}\ge(1-\lambda^j)^{n-1}\ge1-(n-1)\lambda^j\ge1/2.
\]
By \eqref{eq:tail-anchor},
$\norm{x_n}^2\ge\frac14\sum_{j\ge J_n}j^{-2s-1}
\gtrsim (\log n)^{-2s}$,
where $\gtrsim$ means a lower bound up to a positive constant.
For the upper bound, take
$J_n'=\lfloor\log n/(2b_0)\rfloor$. Eventually
$1\le J_n'\le n/2$. For $j\le J_n'$,
$n\Lambda_j\ge n^{1/2}$, so \eqref{eq:filter-bounds}
gives $H_{n,j}\le C_0n^{-1/2}$. Hence
\begin{align*}
 \norm{x_n}^2
 &=\sum_{j=1}^{\infty}j^{-2s-1}H_{n,j}^2\\
 &\le C_0^2 n^{-1}\sum_{j\le J_n'}j^{-2s-1}
                      +\sum_{j>J_n'}j^{-2s-1}
 =O((\log n)^{-2s}).
\end{align*}
This proves the assertion.

\medskip
\noindent\emph{Polynomial case.}
Set $N=\lfloor n/2\rfloor$. By \eqref{eq:filter-bounds},
the contribution of the indices $1\le j\le N$
is comparable to
\begin{equation}\label{eq:head}
 B_n=\sum_{j=1}^{N}j^{-2s-1}\min\{1,n^{-2}j^{2\sigma}\}.
\end{equation}
For $j>n$, $H_{n,j}=1$, so this tail is of order
$n^{-2s}$. The whole contribution from $j>N$ is at most
$\sum_{j>N}j^{-2s-1}=O(n^{-2s})$. We obtain
\begin{equation}\label{eq:poly-total}
 \norm{x_n}^2\asymp B_n+n^{-2s}.
\end{equation}

If $\sigma>1$, split \eqref{eq:head} at
$J=\lfloor n^{1/\sigma}\rfloor$, which lies below $N$ for
large $n$. The contribution of $j\le J$ is
\[
 n^{-2}\sum_{j=1}^{J}j^{2\sigma-2s-1},
\]
and that of $J<j\le N$ is comparable to $J^{-2s}$
by \eqref{eq:tail-anchor} and $J/N\to0$.
The elementary sum estimates are
\[
 \sum_{j=1}^Jj^u\asymp
 \begin{cases}
 J^{u+1},&u>-1,\\
 \log(J+1),&u=-1,\\
 1,&u<-1.
 \end{cases}
\]
They follow by comparison of the sums with the integral of $t\mapsto t^u$.
Using them with exponent $2\sigma-2s-1$, and recalling
$J\asymp n^{1/\sigma}$, gives
\[
 B_n\asymp
 \begin{cases}
 n^{-2s/\sigma},&s<\sigma,\\
 n^{-2}\log n,&s=\sigma,\\
 n^{-2},&s>\sigma.
 \end{cases}
\]
The term $n^{-2s}$ in \eqref{eq:poly-total} does not change
any of these orders. For $\sigma=1$, all $j\le N$ are on
the polynomial side of the minimum in \eqref{eq:head}.
Thus $B_n=n^{-2}\sum_{j\le N}j^{1-2s}$, and the same power-sum
calculation yields the corresponding rates in
\eqref{eq:poly-rates}.

For $0<\sigma<1$, again the head is
$n^{-2}\sum_{j\le N} j^{2\sigma-2s-1}$. When $s<\sigma$ this is
\[
 O(n^{-2+2\sigma-2s})=O(n^{-2s});
\]
when $s=\sigma$ it is
$O(n^{-2}\log n)=O(n^{-2s})$. When $s>\sigma$, the head is
$O(n^{-2})$ and its first term has order $n^{-2}$. With the
tail in \eqref{eq:poly-total} these estimates give
$\norm{x_n}^2\asymp n^{-2\min\{s,1\}}$.
Taking square roots proves all polynomial cases.

\medskip
\noindent\emph{Positive-product case.}
If $\Lambda_j\ge\Lambda_*>0$, the head with $j\le N$ satisfies
$\sum_{j\le N}j^{-2s-1}H_{n,j}^2=O(n^{-2})$
by \eqref{eq:filter-bounds}. Its first term provides a lower
bound of order $n^{-2}$. The tail gives upper and lower bounds
of order $n^{-2s}$ as in \eqref{eq:poly-total}. Therefore
$\norm{x_n}^2\asymp n^{-2}+n^{-2s}$, as claimed.
\end{proof}

\begin{example}\label{ex:polynomial}
For any $\sigma>0$, a realizable polynomial product is obtained by
taking $\lambda_j=j/(j+\sigma)$. Indeed,
\[
 \log\Lambda_m=-\sum_{j=1}^m\log(1+\sigma/j)
               =-\sigma\sum_{j=1}^m j^{-1}+O(1)
               =-\sigma\log m+O(1).
\]
The bounded remainder follows from the Taylor estimate
$|\log(1+x)-x|\le Cx^2$ for sufficiently small nonnegative $x$
and summability of $j^{-2}$; the finitely many other terms are
harmless. Exponentiating gives $\Lambda_m\asymp m^{-\sigma}$.
For $s=1/2$, the geometric profile yields
$\Theta((\log n)^{-1/2})$, the harmonic-product profile gives
$\Theta(n^{-1/2})$, and the positive-product profile in
\eqref{eq:profiles} also gives $\Theta(n^{-1/2})$
when $m_n=n$.
\end{example}

For the next result, the computational work is counted in applications
of individual maps $T_j$ in the direct recursive evaluation
of $W^{(m_k)}$. Each update uses exactly $m_k$ such applications,
and the cumulative count through the computation of $x_n$ is
\begin{equation}\label{eq:work}
 \mathcal W_n=\sum_{k=1}^{n-1}m_k.
\end{equation}
In the coordinate model, $\mathcal W_n$ is the work of a generic
implementation of the nested map. The closed-form coordinate
expressions used in the experiments can reproduce the same iterates
without incurring this full count.

\begin{theorem}\label{thm:work}
Suppose $\inf_j\Lambda_j>0$ and take
$m_n=\lfloor n^\gamma\rfloor$ for some $\gamma>0$. For
the anchor \eqref{eq:source} we have
\begin{equation}\label{eq:workorders}
 \norm{x_n}\asymp n^{-\min\{1,\gamma s\}},\qquad
 \mathcal W_n\asymp n^{1+\gamma},\qquad
 \norm{x_n}\asymp
   \mathcal W_n^{-\min\{1,\gamma s\}/(1+\gamma)}.
\end{equation}
Among the power schedules in this theorem, the last exponent is
maximized by $\gamma=1/s$, with maximal value $s/(1+s)$.
\end{theorem}
\begin{proof}
For $j\le m_{\lfloor n/2\rfloor}$, the first activation time
satisfies $\tau_j\le n/2$. By Lemma~\ref{lem:filter} and the positive
lower bound on $\Lambda_j$, the squared norm of these coordinates
is at most
\[
 C n^{-2}\sum_j j^{-2s-1}=O(n^{-2}).
\]
For $j>m_{\lfloor n/2\rfloor}$, use $H_{n,j}\le1$ and
\eqref{eq:tail-anchor} to bound the squared tail by
$O(n^{-2\gamma s})$. Conversely, coordinate $j=1$ has
$H_{n,1}\asymp n^{-1}$ by \eqref{eq:filter-bounds}, while
all coordinates $j>m_{n-1}$ have $H_{n,j}=1$ and contribute
$\asymp n^{-2\gamma s}$ to the squared norm. Thus
$\norm{x_n}^2\asymp n^{-2}+n^{-2\gamma s}$, proving the first
estimate. Integral comparison of $\sum_{k<n}\lfloor k^\gamma\rfloor$
with $\int_1^n x^\gamma\,dx$ gives the work order, which implies
the third estimate. Finally, $\gamma s/(1+\gamma)$ is
strictly increasing for $0<\gamma\le1/s$, and
$1/(1+\gamma)$ is strictly decreasing for $\gamma\ge1/s$.
They coincide at $\gamma=1/s$, yielding the stated maximum.
\end{proof}

\begin{proposition}\label{prop:slow}
Consider the coordinate iteration \eqref{eq:diagonal-alg} with
any fixed weight profile and any nondecreasing finite prefix schedule
$m_n\to\infty$. For every positive sequence $\rho_n\to0$, there is
a unit anchor $a\in\ell^2$ such that the resulting
$\norm{x_n}$ is not $O(\rho_n)$.
Moreover, the norm error for every unit anchor is bounded above by one,
and its supremum over unit anchors at each finite step is one.
\end{proposition}
\begin{proof}
Choose strictly increasing integers $n_k$ with
$\rho_{n_k}\le k^{-2}$. Inductively choose strictly increasing
indices $j_k>m_{n_k}$, and put
$a=c\sum_{k=1}^{\infty}k^{-1}e_{j_k}$, where
$c=(\sum_{k=1}^{\infty}k^{-2})^{-1/2}$. This is a unit vector.
Since the depths are nondecreasing, coordinate $j_k$ has
not been activated before $x_{n_k}$ is computed. Therefore
$x_{n_k,j_k}=c/k$, by Lemma~\ref{lem:diagonal}, and
$\norm{x_{n_k}}/\rho_{n_k}\ge ck\to\infty$.
For the supremum assertion, $\norm{x_n}\le\norm{a}=1$ follows
from $0\le H_{n,j}\le1$. Choosing $a=e_j$ with $j>m_{n-1}$
gives $x_n=e_j$ (for $n=1$ any unit coordinate suffices).
\end{proof}

\begin{remark}
The coordinate model demonstrates the distinction between the
qualitative convergence theorem and the quantitative hypothesis
\eqref{eq:errorbound}. The anchor's tail, the weight products,
and the number of available constraints determine the attainable
norm rate. A finite prefix cannot give a uniform norm estimate
on the entire unit ball of $\ell^2$ that tends to zero with $n$.
\end{remark}

\section{Computational experiments}\label{sec:numerics}

The following experiments use the same iteration for all three weight
profiles in \eqref{eq:profiles}. The first two experiments use an
infinite-dimensional model for which the entire tail can be accounted
for analytically. The third uses a coupled problem in finite dimension
with a non-singleton solution set and genuinely different equilibrium,
variational inequality and fixed-point operations. We report the number
of applications of individual fixed-point maps in the direct recursion
rather than a hardware-dependent running time. 

Consider \eqref{eq:diagonal-alg} with $m_n=n$, $f(x)=a=(1/j)_{j\ge1}$
and $x_1=a$. Use geometric weights $\lambda_j=0.9$, harmonic-product
weights $\lambda_j=j/(j+1)$, and positive-product weights
$\lambda_j=1-(j+1)^{-2}$. By Lemma~\ref{lem:diagonal},
every coordinate $j>m_{n-1}$ of $x_n$ equals $1/j$. Thus
the exact infinite-dimensional squared error is
\begin{equation}\label{eq:numeric-tail}
 \norm{x_n}^2=\sum_{j=1}^{m_{n-1}}\frac{H_{n,j}^2}{j^2}
       +\frac{\pi^2}{6}-\sum_{j=1}^{m_{n-1}}\frac1{j^2}.
\end{equation}
For $n=1$ the empty sums are understood as zero.
This expression avoids replacing the infinite-dimensional norm
by one computed on a fixed truncation of the space.

\begin{table}[htbp]
\centering
\caption{Norm errors for the infinite coordinate system ($s=1/2$,
$m_n=n$). Each row corresponds to the same iteration count
and the same generic evaluation count for all three profiles.}
\label{tab:diagonal}
\small
\begin{tabular}{@{}rrrrr@{}}
\toprule
$n$ & $\mathcal W_n$ & Geometric & Harmonic & Positive product\\
\midrule
64    & 2,016       & $1.673525\times10^{-1}$ & $1.831339\times10^{-1}$ & $1.291686\times10^{-1}$\\
256   & 32,640      & $1.365827\times10^{-1}$ & $8.943384\times10^{-2}$ & $6.303060\times10^{-2}$\\
1024  & 523,776     & $1.214714\times10^{-1}$ & $4.435536\times10^{-2}$ & $3.131663\times10^{-2}$\\
4096  & 8,386,560   & $1.108662\times10^{-1}$ & $2.212100\times10^{-2}$ & $1.563334\times10^{-2}$\\
16384 & 134,209,536 & $1.027101\times10^{-1}$ & $1.105200\times10^{-2}$ & $7.813543\times10^{-3}$\\
\bottomrule
\end{tabular}
\end{table}

Table~\ref{tab:diagonal} reports values computed from
\eqref{eq:filter} and \eqref{eq:numeric-tail}. The geometric
method gives a smaller error than the harmonic profile in the
first reported row. As the iteration progresses, the geometric
correction becomes very small in high coordinates, and both
alternative profiles yield substantially smaller errors. This
behavior agrees with Theorem~\ref{thm:sharp}: the geometric
profile has logarithmic norm decay, while the other two have
order $n^{-1/2}$ in this example.

The limiting partial product of the positive-product profile is $1/2$,
which keeps the active coordinate correction bounded away from zero.
The remaining error is then largely determined by the finite prefix.
In the geometric case, the small multiplicative coefficient
$\Lambda_j=0.9^j$ delays the effect of already activated coordinates.

The same coordinate model with the positive-product weights is used to
compare $m_n=\lfloor\sqrt n\rfloor$, $m_n=n$ and $m_n=n^2$.
The first activation times are respectively
$\tau_j=j^2$, $\tau_j=j$ and $\tau_j=\lceil\sqrt j\rceil$.
According to Theorem~\ref{thm:work}, the norm errors have
respective orders $n^{-1/4}$, $n^{-1/2}$ and $n^{-1}$.
The corresponding rates in the generic work count
are $\mathcal W_n^{-1/6}$, $\mathcal W_n^{-1/4}$
and $\mathcal W_n^{-1/3}$.

\begin{table}[htbp]
\centering
\caption{Influence of growing prefixes on the norm error and
number of fixed-point evaluations, positive-product profile.}
\label{tab:work}
\small
\begin{tabular}{@{}r rr rr rr@{}}
\toprule
 &\multicolumn{2}{c}{$m_k=\lfloor\sqrt k\rfloor$}
 &\multicolumn{2}{c}{$m_k=k$}
 &\multicolumn{2}{c}{$m_k=k^2$}\\
\cmidrule(lr){2-3}\cmidrule(lr){4-5}\cmidrule(l){6-7}
$n$ & $\mathcal W_n$ & Error & $\mathcal W_n$ & Error
    & $\mathcal W_n$ & Error\\
\midrule
32  & 105   & 0.429159 & 496     & 0.188289 & 10,416     & 0.067237\\
64  & 308   & 0.365904 & 2,016   & 0.129169 & 85,344     & 0.033450\\
128 & 902   & 0.295126 & 8,128   & 0.089880 & 690,880    & 0.016685\\
256 & 2,600 & 0.254055 & 32,640  & 0.063031 & 5,559,680  & 0.008333\\
512 & 7,469 & 0.210832 & 130,816 & 0.044382 & 44,608,256 & 0.004164\\
\bottomrule
\end{tabular}
\end{table}

The entries in Table~\ref{tab:work} use the same exact expression
\eqref{eq:numeric-tail}, with distinct $m_{n-1}$ and first activation
times. The quadratic schedule produces the smallest errors at equal
iteration counts, with a much larger number of map evaluations.
Theorem~\ref{thm:work} describes an asymptotic work--accuracy
trade-off for this power-tail anchor. It also explains why one should
report both iteration count and work when comparing prefix schedules.

Now let $H=C=\R^4$ and use the standard Euclidean norm. For a vector
$x=(x_1,x_2,x_3,x_4)$, define
\[
 \phi(x,y)=\tfrac12\bigl[(y_1-1)^2-(x_1-1)^2\bigr],
 \qquad
 Ax=(0,x_2-3,0,0),\qquad Bx=(0,x_2+1,0,0).
\]
The function $g(x)=(x_1-1)^2/2$ is continuous and convex.
Since $\phi(x,y)=g(y)-g(x)$, the diagonal condition holds,
the monotonicity sum is zero, and the continuity and convexity
conditions (E3)--(E4) follow directly. Its equilibrium set and
the resolvent are
\[
 \EP(\phi)=\{x:x_1=1\},\qquad
 Q_rx=\left(\frac{x_1+r}{1+r},x_2,x_3,x_4\right).
\]
Indeed, on $\R^4$ the resolvent inequality for $v$ is equivalent
to $v-u+r\nabla g(v)=0$, by the convex differentiability of $g$.
Solving that linear equation gives the displayed formula.

The operators $A,B$ are $1$-cocoercive because their differences
are both the orthogonal projection of $x-y$ onto its second
coordinate. Take $\nu=\mu=1/2$. Since $P_C=\id$,
\[
 F_Bx=(x_1,\tfrac12 x_2-\tfrac12,x_3,x_4),\qquad
 Gx=(x_1,\tfrac14 x_2+\tfrac54,x_3,x_4).
\]
The fixed-point set of $G$ is $\{x:x_2=5/3\}$.
The second member of the corresponding variational inequality pair
has second coordinate $1/3$, so the coupled pair involves
different values in that coordinate.

Put $p=(1,5/3,-1,0)$ and define a countable family of affine
orthogonal projections by
\begin{equation}\label{eq:coupled-T}
 b_j=(1,(-1)^j,1+1/j,0),\qquad
 T_jx=x-\frac{\ip{b_j}{x-p}}{\norm{b_j}^2}b_j.
\end{equation}
These maps are nonexpansive because the linear parts are
orthogonal projections onto $b_j^\perp$.
The normals couple all three constrained coordinates. For example,
the first two normals are neither parallel nor orthogonal, so
their associated projections do not commute. Every map fixes
$\{p+we_4:w\in\R\}$. Intersecting the equilibrium and
variational inequality conditions already forces $x_1=1$
and $x_2=5/3$. Then any one of the hyperplane equations forces
$x_3=-1$. It follows that
\begin{equation}\label{eq:coupled-Gamma}
 \Gamma=\{(1,5/3,-1,w):w\in\R\}.
\end{equation}
Use the contraction $f(x)=0.2x+0.8a$ with
$a=(4,-3,2,2)$. The selected solution is
$q=(1,5/3,-1,2)$ because the condition $q=P_\Gamma f(q)$
reduces on the fourth coordinate to $q_4=0.2q_4+0.8(2)$.

We use the initial iterate $x^{(1)}=(-2,4,0,-1)$ and the
parameter choices
\[
 \alpha_n=\frac1{n+1},\qquad m_n=\lfloor\sqrt n\rfloor,\qquad
 (r_n,t_n)=
 \begin{cases}
 (1,1),& n\text{ odd},\\
 (3,1/(n+1)),& n\text{ even}.
 \end{cases}
\]
The $r_n$ and $t_n$ are within the scope of Theorem~\ref{thm:main}.
In this example the implicit map can be computed exactly.
In the variables relative to $p$, $GQ_r$ is diagonal with factors
$d_1=(1+r)^{-1}$, $d_2=1/4$, $d_3=d_4=1$. Hence the implicit
equation gives
\begin{equation}\label{eq:coupled-R}
 (R_{r,t}x)_i=p_i+\frac{td_i}{1-d_i+td_i}(x_i-p_i),
 \quad i=1,2,\qquad
 (R_{r,t}x)_i=x_i,\quad i=3,4.
\end{equation}
The denominator is positive since $t>0$ and $d_i\in(0,1]$.

For this example, Corollary~\ref{cor:finite-reg} applies with $J=1$
and $\theta=1$. To see this, use $r_*=1$ and let
$h=x-p$. The residuals of $Q_1$ and $G$ have sizes
$|h_1|/2$ and $3|h_2|/4$ respectively. Also the residual of $T_1$
equals $|h_1-h_2+2h_3|/\sqrt6$. In particular,
\[
 |h_3|\le\tfrac12\bigl(\sqrt6\norm{x-T_1x}+|h_1|+|h_2|\bigr).
\]
Since $\dist(x,\Gamma)=\sqrt{h_1^2+h_2^2+h_3^2}$,
these three inequalities imply \eqref{eq:finite-reg} with some
finite constant. The condition $2(1-\kappa)>1$ holds here.
Theorem~\ref{thm:rates} thus ensures $O(n^{-1})$ feasibility
and $O(n^{-1/2})$ norm error.

\begin{table}[htbp]
\centering
\caption{Feasibility $d_n=\dist(x^{(n)},\Gamma)$ and norm error
$e_n=\norm{x^{(n)}-q}$ for the coupled problem. The work count
is identical for each profile.}
\label{tab:coupled}
\small
\setlength{\tabcolsep}{3.5pt}
\begin{tabular}{@{}rr rr rr rr@{}}
\toprule
 && \multicolumn{2}{c}{Geometric}
 &\multicolumn{2}{c}{Harmonic}
 &\multicolumn{2}{c}{Positive product}\\
\cmidrule(lr){3-4}\cmidrule(lr){5-6}\cmidrule(l){7-8}
$n$ & $\mathcal W_n$ & $d_n$ & $e_n$ & $d_n$ & $e_n$ & $d_n$ & $e_n$\\
\midrule
16   & 34      & 0.329635 & 0.483540 & 0.494589 & 0.608087 & 0.370278 & 0.512111\\
64   & 308     & 0.083001 & 0.143567 & 0.121209 & 0.168564 & 0.092871 & 0.149490\\
256  & 2,600   & 0.020740 & 0.043889 & 0.030199 & 0.049072 & 0.023281 & 0.045145\\
1024 & 21,328  & 0.005183 & 0.013775 & 0.007544 & 0.014825 & 0.005832 & 0.014031\\
4096 & 172,704 & 0.001296 & 0.004405 & 0.001886 & 0.004613 & 0.001460 & 0.004456\\
\bottomrule
\end{tabular}
\end{table}

The results in Table~\ref{tab:coupled} were obtained by computing
\eqref{eq:coupled-R} and evaluating the nested maps directly, starting
from the innermost projection in each row. The geometric profile
gives the smallest errors among these three choices for this problem.
Its early constraints already determine the complete solution set
together with $Q_r$ and $G$. The geometry of this example differs
from that of the coordinate system, in which every additional
coordinate supplies a new restriction.

The fourth coordinate gives an independent check on the norm
calculation. Both $GQ_r$ and every $T_j$ preserve it. Consequently
\[
 x^{(n+1)}_4-2=\left(1-\frac{0.8}{n+1}\right)(x^{(n)}_4-2).
\]
The product of these factors is of order $n^{-0.8}$, as follows
by taking logarithms and using the summability of $(n+1)^{-2}$.
The free-coordinate error therefore decays more slowly than the
observed feasibility error of order $n^{-1}$. This quantitatively
illustrates the role of viscosity selection in the presence of
a non-singleton solution set.

\section{Conclusion}

We have established a strong convergence framework for a hybrid
viscosity method with a growing family of finite $W$-mappings.
The weighted descent inequality
\eqref{eq:weightedloss} controls the individual fixed-point residuals
using finitely many coefficients for each index. Combined with the
uniform implicit descent estimate, it permits row-dependent weights,
arbitrary growing prefixes, oscillating equilibrium parameters and
implicit parameters approaching zero. The convergence proof operates
directly on the finite maps, which also covers fixed profiles with
a positive limiting product and oscillating $W$-mappings.

The quantitative results give explicit rates under a weighted
H\"older error bound, distinguishing feasibility from approximation
of the viscosity-selected point. The countable coordinate model
shows that the partial-product profile and the prefix schedule can
produce substantially different sharp rates, including the
trade-off between norm accuracy and the number of map evaluations.
The active coupled example also shows that the favorable profile
depends on the geometry of the problem.

Further research could examine adaptive choices of the row weights
based on measured component residuals, and quantitative error bounds
for infinite families with slowly decaying regularity constants.
The finite-level descent inequality provides a starting point for
these questions.

\end{document}